\documentclass[11pt]{article}
\usepackage[margin=2.5cm]{geometry}
\usepackage{amsmath,amssymb,amsthm,cite,enumerate}
\usepackage{booktabs}
\usepackage{graphicx}
\usepackage[hidelinks]{hyperref}
\usepackage{esint}
\usepackage{tikz}
\usetikzlibrary{calc,intersections,through,backgrounds,patterns,arrows.meta, math,through,bending}

\allowdisplaybreaks

\newtheorem{theorem}{Theorem}
\newtheorem{proposition}[theorem]{Proposition}
\newtheorem{lemma}[theorem]{Lemma}
\newtheorem{corollary}[theorem]{Corollary}

\newtheorem*{theorem*}{Theorem}

\theoremstyle{definition}
\newtheorem{definition}[theorem]{Definition}
\newtheorem{remark}[theorem]{Remark}

\newcommand{\wt}{w_\triangle}

\newcommand{\R}{\mathbb{R}}
\newcommand{\N}{\mathbb{N}}
\newcommand{\Z}{\mathbb{Z}}
\newcommand{\Sph}{\mathbb{S}}
\newcommand{\T}{\mathbb{T}}
\newcommand{\eps}{\varepsilon}
\newcommand{\intd}{\mathrm{d}}

\newcommand{\gE}{\gamma_{\mathrm E}}

\numberwithin{equation}{section}
\numberwithin{theorem}{section}

\title{Rigidity of the Abrikosov lattice}
\author{C. B. Muratov\footnote{Dipartimento di Matematica,
    Universit\`a di Pisa, Largo Bruno Pontecorvo 5, 56127 Pisa, Italy}
  \and T. M. Simon\footnote{Institut f\"{u}r Analysis und Numerik,
    Universit\"{a}t M{\"u}nster, 48149 M{\"u}nster, Germany}}
\date{\today}

\begin{document}
\maketitle

\begin{abstract}
  This is a companion report on the computer-assisted proof of
  crystallization for point charges in the plane interacting through
  the two-dimensional (logarithmic) Coulomb potential in the presence
  of a uniform neutralizing background. By building a calibration from
  discrete null-Lagrangians as in our companion paper, we prove that
  triangular lattices uniquely minimize the two-dimensional Coulomb
  energy among all competitors in compatible periodic
  boxes. Furthermore, exploiting the rigidity provided by the
  calibration, we give sufficient conditions for Korn-type
  inequalities and show that the triangular lattice persists as a
  slightly strained Bravais lattice under small deformations of
  compatible boxes. Finally, we show that on square boxes there are
  infinitely many particle numbers for which the minimizers are
  asymptotically slightly strained triangular lattices, and infinitely
  many others for which the energy excess of the minimizers stays
  bounded away from zero. In the interest of a self-contained
  presentation, we provide the same level of detail as in our previous
  report.
\end{abstract}

\section{Introduction}

This is a companion note to \cite{ms:wigner} that provides an
announcement of the computer-assisted proof of crystallization for
point charges in the plane interacting via the two-dimensional, i.e.,
logarithmic, Coulomb potential in the presence of a uniform
neutralizing background. This problem is best known as the one
governing the formation of the Abrikosov vortex lattice in type-II
superconductors \cite{abrikosov57,kleiner64,essmann67,hess89,sandier}.
Logarithmically interacting point particles in the presence of a
uniform neutralizing background also describe quantized vortices in
rotating superfluids and Bose--Einstein condensates
\cite{yarmchuk79,abo-shaeer01,aftalion06}. Similarly, they describe
vortex crystals in magnetized electron columns, which evolve as point
vortices of the two-dimensional Euler equation
\cite{onsager49,fine95}. In statistical mechanics, the same system is
known as the two-dimensional one-component plasma
\cite{baus80,forrester10,serfaty}. At special values of the coupling,
its Boltzmann factor coincides with the eigenvalue density of Ginibre
random matrices \cite{ginibre65} and, by Laughlin's plasma analogy,
with the probability density of fractional quantum Hall states
\cite{laughlin83}. The problem also arises in the two-dimensional
Ohta--Kawasaki model of diblock copolymer melts and in other systems
with long-range interactions of Coulomb type
\cite{ohta86,m:pre02,m:cmp10}. There, at small volume fraction of the
minority phase, the droplets behave as point charges, and their
arrangement is governed by the renormalized energy
\cite{m:cmp10,gms:arma13,gms:arma14}. Beyond physics, configurations
minimizing the logarithmic energy, known as Fekete points, maximize
the Vandermonde determinant and are optimally spread out, which makes
them natural nodes for interpolation and sampling
\cite{ameur12,marzo10,saff}. On the sphere, they provide quasi-uniform
grids for discretization and numerical integration
\cite{saff97,hardin04,borodachov19,sloan04}. Their computation is the
subject of Smale's 7th problem \cite{smale98}, which originates in the
search for explicit well-conditioned polynomials to initialize
homotopy methods for polynomial root finding \cite{shub93}.

Following \cite{petrache17,lewin19}, we consider periodic
configurations. Let $\T^\lambda_N = \sqrt{N} \, \T^\lambda$, where
$\T^\lambda = [0, \lambda^{1/2}) \times [0, \lambda^{-1/2})$ is a
two-dimensional flat torus of area 1 with the aspect ratio
$\lambda \in (0, 1]$, and consider $N$ unit charges with positions
$a_i \in \T^\lambda_N$. Their Coulomb energy is given, up to an
additive constant, by
\begin{align}
  \label{eq:EN2DG}
  E_N(\{a_i\}) = \frac12 \sum_{i \not= j} G_N^\lambda(a_i - a_j),
\end{align}
where $G_N^\lambda$ is, up to a factor of $2 \pi$, the zero-mean
periodic Green's function of the Laplacian in $\T_N^\lambda$, i.e.,
the unique periodic distributional solution of
\begin{align}
  \label{eq:G2D}
  -\Delta G_N^\lambda = 2 \pi \left( \sum_{p \in \sqrt{N \lambda} \,
  \Z \times \sqrt{N / \lambda} \, \Z} \delta_p - N^{-1} \right),
  \qquad \int_{\T_N^\lambda} G_N^\lambda \, d^2 x = 0,
\end{align}
where $\delta_p$ is the two-dimensional delta-function centered at
$p \in \R^2$. Note that $G_N^\lambda(x) = -\log|x| + R_N^\lambda(x)$,
where $R_N^\lambda(x)$ is the regular part of the Green's function
that admits a continuous extension at $x = 0$. We will be primarily
concerned with the case $\lambda = 1$ and $N \gg 1$, but will also
allow $\lambda$ to be equal or close to $\lambda_0 = 1 / \sqrt{3}$, as
no compatible tori exist with the triangular lattice for $\lambda = 1$
and any $N \in \N$.

For a covolume-one Bravais lattice $\Lambda \subset \R^2$ that fits
exactly $N$ charges into $\T^\lambda_N$, the energy per particle,
renormalized by the self-interaction of the charges, is independent of
$N$ and $\lambda$ and is expressed through the derivative at $s = 0$
of the Epstein zeta function
$Z_\Lambda(s) = \sum_{p \in \Lambda \backslash \{0\}} |p|^{-2s}$ or,
equivalently, through the Dedekind eta function by the Kronecker limit
formula \cite{chen07arma,sandier12,serfaty}. In this class the energy
is uniquely minimized, up to translations and rotations, by the
covolume-one triangular lattice $\Lambda = \triangle$, where
\begin{align}
  \label{eq:triang}
  \triangle = v_1 \mathbb Z + v_2 \mathbb Z, \qquad v_1 = (
  2 d_\triangle, 0), \qquad v_2 = (d_\triangle, d_\triangle \sqrt{3}),
\end{align}
with $d_\triangle = 1/\sqrt[4]{12}$ being its half-period
\cite{montgomery88,chen07arma,sandier12}. We denote the corresponding
minimal value of the renormalized energy per particle by
$w_\triangle$; it is given explicitly in \eqref{eq:wtri} below.

In the Ginzburg--Landau theory of superconductivity, the arrangement
of the vortices at the scale of the intervortex distance is governed
by the renormalized energy $W$ of Sandier and Serfaty
\cite{sandier12,sandier,serfaty-coulomb}, which also determines the
next-order asymptotics of the ground state energy of two-dimensional
Coulomb gases \cite{sandier15,petrache17,serfaty}. For periodic
configurations, $W$ coincides, up to normalization, with the energy
per particle associated with \eqref{eq:EN2DG} \cite{petrache17}.
Sandier and Serfaty conjectured that the triangular lattice minimizes
$W$ among all configurations of points in the plane with unit density
\cite{sandier12}. By \cite{betermin18r}, this conjecture is equivalent
to the conjecture of Brauchart, Hardin and Saff on the term of order
$n$ in the asymptotic expansion of the minimal logarithmic energy of
$n$ points on the sphere \cite{brauchart12}. The minimal value of $W$
was recently claimed in an AI-generated manuscript
\cite{openai26coulomb}. It also follows, via \cite{petrache20}, from
the proof of the two-dimensional Cohn--Kumar conjecture
\cite{cohn07} claimed in \cite{openai26universal,openai26atomic}.
These results have not yet been independently verified.

In this note, we announce a direct proof of a universal lower bound by
$w_\triangle$ for the renormalized Coulomb energy per particle
associated with \eqref{eq:EN2DG} on all flat tori. The bound is
attained exactly on compatible tori, where the minimizers are unique
up to translations and compatible rotations, e.g., for
$\lambda = 1/\sqrt{3}$ and $N = 2 n^2$ with $n \in \N$. This yields
the conjecture of Sandier and Serfaty and, via \cite{betermin18r},
that of Brauchart, Hardin and Saff. We also show that the crystalline
minimizers on compatible tori persist as small affine distortions of
the triangular lattice under small deformations of the torus. We then
quantify the deviations of the energy minimizing configurations from
the triangular lattice via rigidity estimates in terms of the energy
excess, which control the number of ill-behaved Voronoi cells, as well
as the Voronoi cell deviations from a regular hexagon of unit
area. Finally, on square tori we find infinitely many particle numbers
for which the minimizers are asymptotically Bravais lattices obtained
by a small affine distortion of the triangular lattice, and infinitely
many others for which the energy excess of the minimizers stays
bounded away from zero.

The proofs have been obtained in a collaboration between the authors
and the AI tools (Claude Opus 5.5 and GPT-6 Astra), using
\cite{openai26coulomb} as a starting point. They are based on a global
calibration built from discrete null-Lagrangians of the Voronoi
tessellation of the configuration introduced in \cite{ms:wigner},
whose calibration property is verified by certified interval
arithmetic. In Section~\ref{sec:results} we introduce the setting and
state our main results, and in Section~\ref{sec:outline} we outline
the construction of the calibration and the proof of
minimality. Further details of the proofs will be given in a
forthcoming paper.

\paragraph{Acknowledgements}
C.B.M. is a member of INdAM/GNAMPA and acknowledges the MUR Excellence
Department Project awarded to the Department of Mathematics,
University of Pisa, CUP I57G22000700001. T.M.S. is funded by the
Deutsche Forschungsgemeinschaft (DFG, German Research Foundation)
under Germany's Excellence Strategy EXC 2044/2–390685587, Mathematics
Münster: Dynamics–Geometry–Structure. The authors acknowledge the use
of AI tools (Claude Opus 5.5 and GPT-6 Astra) and take full
responsibility for the paper's content.

\section{Setup and main results}
\label{sec:results}

To understand how a macroscopically large collection of point charges
organizes itself under Coulomb interactions, we assume that the
configuration repeats periodically on some large but finite scale; see
\cite{lewin19} for a discussion of this setting.

\begin{definition}
  For the aspect ratio $\lambda \in (0, 1]$, recall that
  $\T^\lambda := [0, \lambda^{1/2}) \times [0, \lambda^{-1/2})$ is a
  two-dimensional flat torus of area 1 and let
  $\T^\lambda_N := \sqrt{N} \T^\lambda$. We also identify
  $\T^\lambda_N$ with
  $\R^2 / (\sqrt{N \lambda} \, \Z \times \sqrt{N / \lambda} \, \Z)$.
  The \emph{admissible class} of $N$ distinct particles, each carrying
  a unit charge in $\T_N^\lambda$, is
\begin{align}
  \mathcal{A}^\lambda_{N} := \Big\{ \{a_i\}_{i=1}^N \subset \T_N^\lambda:  a_i
  \neq a_j \text{ for } i\neq
  j\Big\}.
\end{align}
Each point $a_i \in \T^\lambda_N$ is the position of the $i$-th charged
particle in the plane.
\end{definition}

Physically, the system consists of $N$ unit charges in a uniform
background of opposite charge that makes $\T^\lambda_N$
charge-neutral.

\begin{definition}
  \label{def:U}
  Let $N \in \N$.  The \emph{Coulomb potential} associated with the
  point charges $\{a_i\} \in \mathcal{A}_N^\lambda$ is the unique
  periodic distributional solution $U : \T_N^\lambda \to \R$ of the
  equation
  \begin{align}
    -\Delta U (x)  = 2\pi \left(\sum_{i=1}^N
    \delta_{a_i}(x) - 1 \right)
  \end{align}
  that is continuous outside $\{a_i\}$ and satisfies
  $\int_{\T^\lambda_N} U \, \intd x = 0$.  For $1 \leq i \leq N$ we
  subtract the singular contribution of the $i$-th particle to get the
  \emph{regular part} of the potential in the neighborhood of $a_i$:
  \begin{align}
    U^\mathrm{reg}_i (x) := U(x) + \log |x-a_i|,
  \end{align}
  where $| \cdot |$ denotes the Euclidean distance in
  $\R^2 / (\sqrt{N \lambda} \, \Z \times \sqrt{N/\lambda} \, \Z)$, and
  we extended $U^\mathrm{reg}_i$ by continuity to $a_i$.  In total, the
  \emph{Coulomb energy density} of
  $\{a_i\} \in \mathcal{A}_N^\lambda$ is then
  \begin{align}
    w(\{a_i\}) := \frac{1}{2N} \sum_{i=1}^N U^\mathrm{reg}_i(a_i).
  \end{align}
  We note that for every fixed $N$ and $\lambda$, the minimum of $w$
  over $\mathcal A_N^\lambda$ is attained. Indeed, by superposition
  and translation invariance we have
  \begin{align*}
    w(\{a_i\})
    = \frac12 \lim_{x \to 0} \left( G^\lambda_N(x) + \log |x| \right)
    +\frac{1}{2N}\sum_{i\neq j}G_N^\lambda(a_i-a_j),
  \end{align*}
  and as $G_N^\lambda(x)=-\log |x|+ R_N^\lambda(x)$ with
  $R_N^\lambda(x)$ continuous, the limit in the above expression
  exists.  Furthermore, since $w$ tends to $+\infty$ whenever two
  particles collide and $G_N^\lambda$ is bounded from below,
  compactness of $(\T_N^\lambda)^N$ yields existence of minimizers.

  Similarly, we can define the energy density of the covolume-one
  triangular lattice $\triangle$ by solving
  \begin{align}
    -\Delta U_\triangle (x)  = 2\pi \left(\delta_0(x) - 1\right)
  \end{align}
  distributionally for $U_\triangle : \R^2 / \triangle \to \R$,
  continuous outside the origin and with zero mean.  The regular part
  is $U^\mathrm{reg}_\triangle(x) := U_\triangle(x) + \log |x|$, again
  after continuous extension to 0, and
  \begin{align}
    w_\triangle := \frac12 U^\mathrm{reg}_\triangle(0).
  \end{align}
\end{definition}

An equivalent expression for the energy density is
\begin{align}
  \label{eq:wW}
  w(\{a_i\}) = \frac1N \lim_{\eps \to 0} \left( \frac{1}{4 \pi}
  \int_{\T_N^\lambda \setminus \cup_{i=1}^N B_\eps(a_i)} |\nabla
  U|^2 \, \intd x + \frac{N}{2} \log \eps \right).
\end{align}
Thus $4 \pi w(\{a_i\})$ is the renormalized energy of the periodic
configuration in the sense of \cite{sandier12,sandier15}, normalized
as in \cite{petrache17}. The Kronecker limit formula gives
$w_\triangle$ in closed form \cite{lang}:
\begin{align}
  \label{eq:wtri}
  w_\triangle = -\frac12 \log \left( 2 \pi \, \sqrt{\operatorname{Im}
  \omega} \, |\eta(\omega)|^2 \right) \approx -0.6605587142, \qquad
  \omega = e^{i \pi / 3},
\end{align}
with $\eta$ the Dedekind eta function.

\subsection{Minimality}

Our first main result asserts that, for every aspect ratio
$\lambda \in (0, 1]$ and every $N \in \N$, no configuration
$\{a_i\} \in \mathcal{A}_N^\lambda$ has a Coulomb energy density below
that of the triangular lattice. This holds whether or not
$\T_N^\lambda$ is compatible with a triangular lattice, in the
following sense.

\begin{definition}
  \label{def:compat}
  Let $\lambda \in (0,1]$ and $N \in \N$.  We say that $\T_N^\lambda$
  is compatible with a covolume-one triangular lattice if there exists
  $R \in \operatorname{SO}(2)$ such that $R\triangle$ is
  $\T_N^\lambda$-periodic as a subset of $\R^2$. Such an $R$ is
  referred to as compatible.
\end{definition}

Compatible tori exist in abundance: for instance, $\T^\lambda_N$ is
compatible whenever $\lambda = 1/\sqrt{3}$ and $N = 2n^2$ with
$n \in \N$. Finding all of them is a classical arithmetic question,
conveniently phrased in terms of the Eisenstein integers
$\Z[e^{i\pi/3}]$; see, e.g., \cite{hardy,conway,bernstein97}. A
necessary condition for compatibility is that $\lambda$ be a rational
multiple of $\sqrt{3}$. For $\lambda = 1 / \sqrt{3}$, the torus is
compatible precisely when $N = 2 L$ with $L = m^2 + m n + n^2$ a
L\"oschian number, $m, n \in \Z$. Modulo $\pi/3$, only finitely many
compatible rotations exist, and for $\lambda = 1 / \sqrt{3}$ there is
exactly one if and only if $N = 2 m^2 \cdot 3^{n-1}$, where
$m,n \in \N$ and all prime factors of $m$ are $\equiv 2 \pmod 3$
\cite{conway}.

\medskip

We can now formulate the minimality of $\triangle$.

\begin{theorem}\label{thm:bound}
  For $N \in \N$ and aspect ratio $\lambda \in (0, 1]$, consider $N$
  distinct particles arranged in $\T_N^\lambda$, i.e., let
  $\{a_i\} \in \mathcal A^\lambda_N$.  Then the following hold:
  \begin{enumerate}[(i)]
  \item We have a universal lower bound
    \begin{align}\label{eq:universal_bound}
      w(\{a_i\}) \geq w_\triangle.
    \end{align}
  \item If $\T_N^\lambda$ is compatible with a covolume-one triangular
    lattice, we have equality in the universal bound if and only if
    there exists a compatible $R \in \operatorname{SO}(2)$ such that
    $\{a_i\} = (a_1 + R\triangle )\cap \T_N^\lambda$.  There
    exist at most finitely many such $R$.
  \item If $\T_N^\lambda$ is not compatible with a covolume-one
    triangular lattice, the universal lower bound is not attained.
\end{enumerate}
\end{theorem}

\begin{remark}\label{remark:minimality}
  Some comments are in order.
  \begin{enumerate}[a)]
  \item The rectangular torus $\T^\lambda_N$ may be replaced in
    Theorem \ref{thm:bound} by any torus
    $\T_{\Lambda_N} = \R^2 / \Lambda_N$, where
    $\Lambda_N \subset \R^2$ is a Bravais lattice of covolume $N$,
    i.e., by a periodic parallelogram of area $N$.

  \item On square tori, $\lambda = 1$, no $\T_N^\lambda$ is
    compatible, yet the bound \eqref{eq:universal_bound} is
    asymptotically sharp:
    \begin{align}
      \lim_{N \to \infty} \min_{\mathcal{A}_N^\lambda} w = w_\triangle.
    \end{align}
    Equivalently, the excess
    $N (\min_{\mathcal{A}_N^\lambda} w - w_\triangle)$ of the
    minimizers is sublinear in $N$.

  \item Let $\lambda = 1 / \sqrt{3}$ and $N = 2 m^2 \cdot 3^{n-1}$,
    where $m,n \in \N$ and all prime factors of $m$ are
    $\equiv 2 \pmod 3$. Then, up to translations, $w$ has the unique
    minimizer
    $\left( R_{\frac{(n-1) \pi} {2}} \triangle \right) \cap
    \T^\lambda_N$, with $R_\theta \in \operatorname{SO}(2)$ denoting
    the rotation by the angle $\theta$.
  \end{enumerate}
\end{remark}

Theorem \ref{thm:bound}(i), together with the periodic approximation
results of Petrache and Serfaty \cite[Propositions 1.4(4) and
1.5(2)]{petrache17}, which cover the two-dimensional logarithmic case,
yields a statement for the renormalized energy of Sandier and Serfaty
in the whole plane.

\begin{corollary}\label{cor:planar}
  The triangular lattice $\triangle$ minimizes the renormalized energy
  $W$ of \cite{sandier12,sandier15} among all configurations of
  points in the plane with unit density, and in the normalization of
  \cite{petrache17} we have
  \begin{align}
    \min W = 4 \pi w_\triangle.
  \end{align}
\end{corollary}

\noindent Via \cite[Theorem 1.5]{betermin18r}, Corollary
\ref{cor:planar} shows that the coefficient of the order-$n$ term in
the asymptotics of the minimal logarithmic energy of $n$ points on the
unit sphere $\Sph^2$ takes the value predicted by Brauchart, Hardin
and Saff \cite{brauchart12}. Likewise, \cite{sandier12} shows that, in
the regime studied there, the vortices of Ginzburg--Landau minimizers,
blown up at the scale of the intervortex distance, are distributed
according to minimizers of $W$; the minimal value of $W$ is therefore
attained by the Abrikosov lattice. Note, however, that Corollary
\ref{cor:planar} says nothing about uniqueness of the minimizers of
$W$ among infinite configurations: finite defects do not change an
energy per unit area. Nevertheless, on large square tori the
minimizers are locally triangular lattices, except on a vanishing
fraction of the torus. More precisely, fix $\ell > 0$ and $\eps > 0$,
and call a point $x \in \T^1_N$ \emph{regular} for a minimizer of $w$
over $\mathcal A^1_N$ if there is a rotated and translated copy
$\Lambda$ of $\triangle$ such that every charge in $B_\ell(x)$ lies
within $\eps$ of a point of $\Lambda$ and every point of $\Lambda$ in
$B_\ell(x)$ lies within $\eps$ of a charge. Then the area fraction of
the points of $\T^1_N$ that are not regular tends to zero as
$N \to \infty$. This follows from the fact that, by Proposition
\ref{prop:separation}, the excess in \eqref{eq:exact} below is a sum
of nonnegative local terms which vanish only at the triangular
lattice, together with the sublinear growth of the excess in Remark
\ref{remark:minimality}(b).

Next, we show that a slight deformation of a torus that fits the
triangular lattice exactly results in a purely affine distortion of
the crystal. Such a deformation models a small compression of the
sample along one of the coordinate axes. The next theorem asserts
that for small enough loads the lattice survives, at least in some of
the orientations that are optimal in the unloaded state. To keep
things simple, we perturb around $\lambda_0 = 1 / \sqrt{3}$.

\begin{theorem}\label{thm:persist}
  Let $\lambda_0 = 1/\sqrt{3}$ and $N \in \N$ be such that
  $\T_N^{\lambda_0}$ is compatible with a covolume-one triangular
  lattice.  Then there exists $\delta = \delta(N)>0$ with the
  following property: Let $(R_i)_{i=1}^n$ be the rotations (modulo
  $\pi/3$), such that $R_i \triangle$ is $\T_N^{\lambda_0}$-periodic.
  Let $\lambda \in (\lambda_0 - \delta, \lambda_0 + \delta)$ and
  $L_\lambda := \operatorname{diag} (\sqrt{\lambda / \lambda_0},
  \sqrt{\lambda_0 / \lambda}) \in \R^{2\times2}$.  Then the
  minimizers of $w$ over $\mathcal{A}_N^\lambda$ are given (up to
  translations) by $L_\lambda R_j \triangle \cap \T_N^\lambda$ for any
  $1 \leq j \leq n$ that attains
  $\displaystyle \min_{1 \leq i \leq n} w(L_\lambda R_i \triangle \cap \T_N^\lambda)$.
\end{theorem}

\begin{remark}
  As in Remark \ref{remark:minimality}(a), the diagonal maps
  $L_\lambda$ may be replaced by arbitrary
  $L \in \operatorname{SL}_2(\R)$, i.e., $L \in \R^{2\times 2}$ with
  $\det L =1$, close to the identity; the torus
  $\T^{\lambda_0}_N$ is then also slightly sheared. Moreover, in the
  situation of Remark \ref{remark:minimality}(c), the minimizer is a
  small affine distortion of the only compatible triangular lattice,
  so the Cauchy--Born rule (see below) is valid for small enough
  compressive loads.
\end{remark}

\subsection{Rigidity}\label{sec:rigidity}

We next address rigidity (for a detailed discussion of the state of
the art in discrete particle systems, see \cite{ms:wigner}).  To
describe the long-range linear deformation, we need to quantify how
well $\triangle$ fits into $\T_N^\lambda$.  Recall that every
covolume-one lattice $\Lambda \subset \R^2$ is of the form
$\Lambda = L \triangle$ with $L \in \operatorname{SL}_2(\R)$.

\begin{definition}
  For $L \in \operatorname{SL}_2(\R)$, we define the logarithmic
  strain $\eps(L) \geq 0$ to be such that the singular values of $L$
  are $e^{\pm\eps(L)}$.  We say that $L$ is compatible with
  $\T^\lambda_N$ if $L \triangle$ is $\T^\lambda_N$-periodic, and in
  this case we call $D^\lambda_N(L) := L^{-1} \T^\lambda_N$ the
  periodic reference domain associated with $L$.
\end{definition}

\noindent Clearly, $\eps(L) = 0$ if and only if $L$ is a rotation.

\medskip

The rigidity theorem is formulated in terms of the total excess of a
configuration $\{a_i\} \in \mathcal{A}_N^\lambda$,
\begin{align}
  E(\{a_i\}):=N(w(\{a_i\})-\wt).
\end{align}

\begin{theorem}\label{thm:rigidity}
  There exist explicit, universal constants $c > 0$ and $C>0$, and
  $\alpha_0 \in (0, {\pi \over 30})$ and
  $\delta_0 \in (0, \frac{1}{10} d_\triangle)$, with the following
  properties: Let $\lambda \in (0,1]$, let $N \in \N$, and let
  $\{a_i\} \in \mathcal{A}_N^\lambda$ be such that all particles,
  including their periodic copies, are at least distance $2d_0$
  apart, where $d_0$ is as in Proposition \ref{prop:separation}.
  \begin{enumerate}[(i)]
  \item For all but up to $c^{-1} E(\{a_i\})$ particles, the Voronoi
    cells are \emph{well-behaved} in the sense that they are all
    hexagons, the distance from the generator to the supporting line
    of each edge lies in
    $[d_\triangle - \delta_0, d_\triangle + \delta_0]$, with the
    closest point on the edge, and the angle between the outward
    normals of the adjacent edges lies in
    $[{\pi \over 3} - \alpha_0, {\pi \over 3} + \alpha_0]$.
  \item If all Voronoi cells are well-behaved, there exists a
    compatible $ L \in \operatorname{SL}_2(\R)$ and
    $u : \R^2 \to \R^2$ piecewise affine and $D^\lambda_N(L)$-periodic
    such that we have
    \begin{align}
      \{a_i\} & = \T^\lambda_N \cap \left( L + u \right)(\triangle),
    \end{align}
    where the sites are labeled by the Delaunay triangulation of
    $\{a_i\}$ and $u$ is the piecewise affine interpolation, on the
    triangles of $\triangle$, of their displacements, and the
    Korn-type inequality
    \begin{align}\label{eq:korn}
      \int_{D^\lambda_N(L)} |\nabla u|^2 \intd x + 4 N \sinh^2
      \eps(L) 
      &  \leq C E(\{a_i\}). 
    \end{align}
  \end{enumerate}
\end{theorem}

Consequently, for configurations satisfying the separation hypothesis
of Theorem \ref{thm:rigidity}, the Korn-type inequality
\eqref{eq:korn} holds as soon as the excess is below $c$. By
Proposition \ref{prop:separation} below, every minimizer of $w$ over
$\mathcal A^\lambda_N$ with $N \geq 2$ satisfies this hypothesis,
provided $\sqrt{N \lambda} \geq 2 d_0$. Hence the structure of a
minimizer is governed by its total excess, which bounds both the
number of ill-behaved cells and the distance to a Bravais lattice. One
might guess that the excess becomes small for every large $N$, once
finite size effects are washed out.  Surprisingly, this is not the
case: the excess of the minimizers depends on the number of particles
in an essential way. We illustrate this for square tori.

\begin{theorem}
  \label{thm:goodbad}
  Let $\lambda = 1$ and $N \in \N$. Then there exist
  $N_\mathrm{good} \geq N$ and $N_\mathrm{bad} \geq N$ with the
  following properties:
  \begin{enumerate}[(i)]
  \item Any minimizer of $w$ over
    $\mathcal{A}^\lambda_{N_\mathrm{good}}$ only has well-behaved
    cells, and thus the inequality \eqref{eq:korn} holds. Furthermore,
    every minimizer is of the form
    $\{a_i\} = \T^\lambda_{N_\mathrm{good}} \cap (L + u)(\triangle)$
    for some compatible $L \in \operatorname{SL}_2(\R)$, where
    $\eps(L) \to 0$ and $\int_{D^\lambda_{N_\mathrm{good}}(L)} |\nabla
    u|^2 \intd x \to 0$ as $N_\mathrm{good} \to \infty$. In
    particular, minimizers are asymptotically Bravais lattices.
  \item Any minimizer of $w$ over
    $\mathcal{A}^\lambda_{N_\mathrm{bad}}$ has excess
    $E(\{a_i\}) \geq c'$, where $c' > 0$ is independent of
    $N_\mathrm{bad}$. In particular, the minimizers on
    $\T^\lambda_{N_\mathrm{bad}}$ stay a fixed amount of energy away
    from the triangular lattice.
  \end{enumerate}
\end{theorem}
\noindent On square tori with $N$ large enough, a minimizer with an
ill-behaved cell cannot be a Bravais lattice. Indeed, the Voronoi
cells of a Bravais lattice are all congruent, so one ill-behaved cell
means $N$ of them, and a simple count of defects then yields
$E \geq c N$ with $c > 0$ independent of $N$. This is incompatible
with the sublinear growth of the excess of minimizers as
$N \to \infty$.

\section{Outline of the strategy}\label{sec:outline}

Here we sketch the main ideas behind the minimality of the triangular
lattice, Theorem \ref{thm:bound}, and behind the rigidity estimates of
Theorem \ref{thm:rigidity}, by presenting the calibration argument
without full proofs.  The remaining conclusions rely on more standard
arguments and are deferred to the forthcoming paper. The
null-Lagrangians are constructed exactly as in \cite{ms:wigner}; we
include the construction verbatim to keep the presentation
self-contained.

\subsection{Null-Lagrangians of charged, convex
  polygons} \label{sec:decomposition_cell}

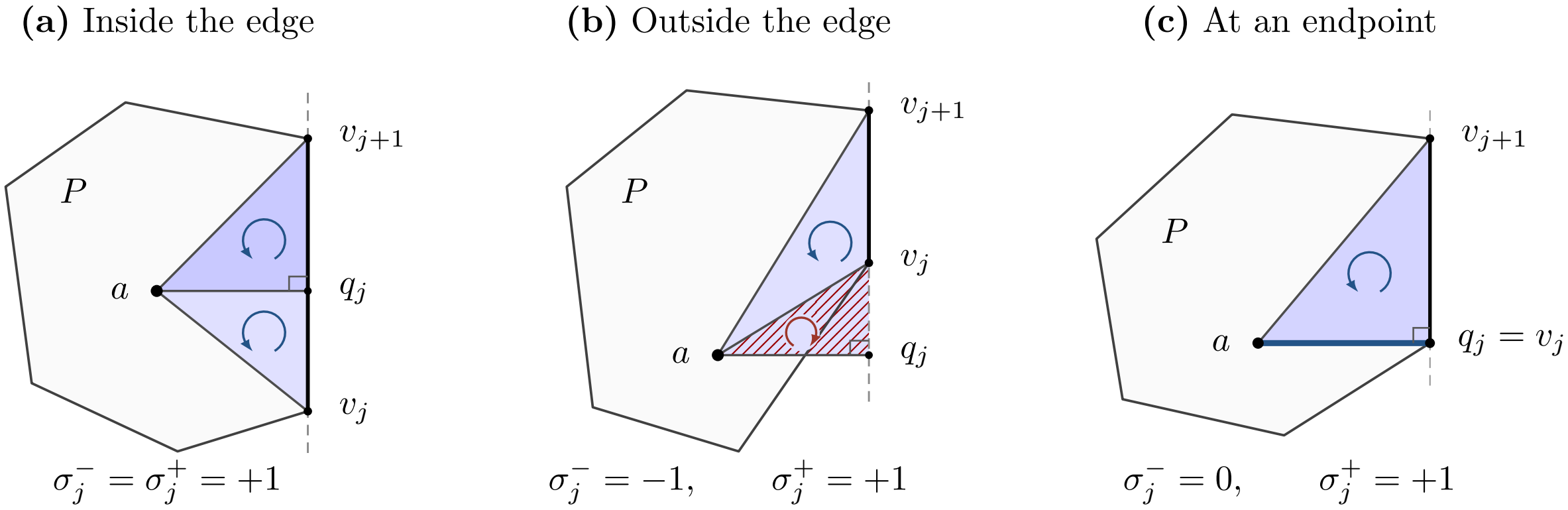
\begin{figure}[t]
  \centering
\begin{tikzpicture}[x=1.04cm,y=.80cm,
  every node/.style={font=\small},
  polygon/.style={draw=black!75,line width=.7pt,line join=round},
  ray/.style={draw=black!70,line width=.65pt},
  support/.style={draw=black!45,densely dashed,line width=.55pt},
  positive/.style={fill=blue!12},
  negative/.style={pattern=north east lines,pattern color=red!60!black}]
\definecolor{signblue}{RGB}{35,83,135}
\definecolor{signred}{RGB}{157,55,42}

\begin{scope}
  \coordinate (a) at (1.85,1.90);
  \coordinate (b) at (3.30,0.40);
  \coordinate (c) at (3.30,3.80);
  \coordinate (q) at (3.30,1.90);
  \path[fill=black!2] (b)--(c)--(1.55,4.25)--(0.40,3.20)
       --(0.65,0.75)--(2.05,-0.10)--cycle;
  \path[positive] (a)--(q)--(b)--cycle;
  \path[fill=blue!21] (a)--(q)--(c)--cycle;
  \draw[support] (3.30,-0.12)--(3.30,0.40);
  \draw[support] (3.30,3.80)--(3.30,4.40);
  \draw[polygon] (b)--(c)--(1.55,4.25)--(0.40,3.20)
       --(0.65,0.75)--(2.05,-0.10)--cycle;
  \draw[ray] (b)--(a)--(c);
  \draw[ray] (a)--(q);
  \draw[line width=1.1pt] (b)--(c);
  \draw[black!65,line width=.5pt] (3.12,1.90)--(3.12,2.08)--(3.30,2.08);
  \fill (a) circle (1.7pt) node[left=4pt] {$a$};
  \fill (b) circle (1.2pt) node[right=5pt] {$v_j$};
  \fill (c) circle (1.2pt) node[right=5pt] {$v_{j+1}$};
  \fill (q) circle (1.1pt) node[right=5pt] {$q_j$};
\begin{scope}[shift={(2.88,1.38)},x=1cm,y=1cm]
  \draw[signblue,line width=.65pt,-{Latex[bend,length=1.3mm,width=1.0mm]}]
    (-60:2.1mm) arc[start angle=-60,end angle=240,radius=2.1mm];
\end{scope}
\begin{scope}[shift={(2.88,2.53)},x=1cm,y=1cm]
  \draw[signblue,line width=.65pt,-{Latex[bend,length=1.3mm,width=1.0mm]}]
    (-60:2.1mm) arc[start angle=-60,end angle=240,radius=2.1mm];
\end{scope}
  \node at (1.05,3.15) {$P$};
  \node[anchor=south] at (1.95,4.85) {\textbf{(a)} Inside the edge};
  \node at (1.95,-.48) {$\sigma_j^- = \sigma_j^+ = +1$};
\end{scope}

\begin{scope}[xshift=5.60cm]
  \coordinate (a) at (1.85,1.10);
  \coordinate (b) at (3.30,2.25);
  \coordinate (c) at (3.30,4.15);
  \coordinate (q) at (3.30,1.10);
  \path[fill=black!2] (b)--(c)--(1.55,4.40)--(0.40,3.20)
       --(0.65,0.45)--(2.05,-0.10)--cycle;
  \path[positive] (a)--(q)--(c)--cycle;
  \path[positive] (a)--(q)--(b)--cycle;
  \path[negative] (a)--(q)--(b)--cycle;
  \draw[support] (3.30,0.52)--(b);
  \draw[support] (c)--(3.30,4.55);
  \draw[polygon] (b)--(c)--(1.55,4.40)--(0.40,3.20)
       --(0.65,0.45)--(2.05,-0.10)--cycle;
  \draw[ray] (a)--(c);
  \draw[ray] (a)--(b);
  \draw[ray] (a)--(q);
  \draw[line width=1.1pt] (b)--(c);
  \draw[black!65,line width=.5pt] (3.12,1.10)--(3.12,1.28)--(3.30,1.28);
  \fill (a) circle (1.7pt) node[left=4pt] {$a$};
  \fill (b) circle (1.2pt) node[right=5pt] {$v_j$};
  \fill (c) circle (1.2pt) node[right=5pt] {$v_{j+1}$};
  \fill (q) circle (1.1pt) node[right=5pt] {$q_j$};
\begin{scope}[shift={(2.65,1.38)},x=1cm,y=1cm]
  \fill[blue!12] (0,0) circle[radius=1.85mm];
  \draw[signred,line width=.65pt,-{Latex[bend,length=1.3mm,width=1.0mm]}]
    (240:1.5mm) arc[start angle=240,end angle=-60,radius=1.5mm];
\end{scope}
\begin{scope}[shift={(2.93,2.5)},x=1cm,y=1cm]
  \draw[signblue,line width=.65pt,-{Latex[bend,length=1.3mm,width=1.0mm]}]
    (-60:2.1mm) arc[start angle=-60,end angle=240,radius=2.1mm];
\end{scope}
  \node at (1.05,3.15) {$P$};
  \node[anchor=south] at (1.95,4.85) {\textbf{(b)} Outside the edge};
  \node at (1.95,-.48) {$\sigma_j^- = -1,\qquad \sigma_j^+ = +1$};
\end{scope}

\begin{scope}[xshift=11.20cm]
\coordinate (a) at (1.65,1.25);
\coordinate (b) at (3.30,1.25);
\coordinate (c) at (3.30,3.80);
\path[fill=black!2] (b)--(c)--(1.40,4.10)--(.10,2.55)--(.35,.55)--(1.90,.10)--cycle;
\path[fill=blue!17] (a)--(b)--(c)--cycle;
\draw[black!75,line width=.7pt,line join=round]
  (b)--(c)--(1.40,4.10)--(.10,2.55)--(.35,.55)--(1.90,.10)--cycle;
\draw[black!40,densely dashed] (3.30,.72)--(b);
\draw[black!40,densely dashed] (c)--(3.30,4.18);
\draw[line width=1pt] (b)--(c);
\draw[black!70,line width=.65pt] (a)--(c);
\draw[signblue,line width=1.7pt] (a)--(b);
\draw[black!65,line width=.5pt] (3.14,1.25)--(3.14,1.44)--(3.30,1.44);
\fill (a) circle (1.6pt) node[left=4pt] {$a$};
\fill (b) circle (1.4pt) node[right=4pt] {$q_j=v_j$};
\fill (c) circle (1.2pt) node[right=5pt] {$v_{j+1}$};
\node at (.85,2.65) {$P$};
\begin{scope}[shift={(2.72,2.12)},x=1cm,y=1cm]
  \draw[signblue,line width=.65pt,-{Latex[bend,length=1.3mm,width=1.0mm]}]
    (-60:2.1mm) arc[start angle=-60,end angle=240,radius=2.1mm];
\end{scope}
\node[anchor=south] at (1.95,4.85) {\textbf{(c)} At an endpoint};
\node at (1.95,-.48) {$\sigma_j^-=0,\qquad \sigma_j^+=+1$};
\end{scope}

\end{tikzpicture}
  \caption{The signed decomposition generated by one edge of a convex
    polygon $P$ containing the charge $a$. Here $q_j$ denotes the
    orthogonal projection of $a$ onto the line through
    $[v_j,v_{j+1}]$.  (a) When $q_j$ is in the relative interior of
    the edge, the two right triangles carry the positive orientation.
    (b) When $q_j$ lies past $v_j$, the larger right triangle
    $\operatorname{conv}\{a,q_j,v_{j+1}\}$ carries the positive and
    the smaller one $\operatorname{conv}\{a,q_j,v_j\}$ (hatched) the
    negative orientation; removing the latter from the former leaves
    the sector $\operatorname{conv}\{a,v_j,v_{j+1}\}$.  (c) When
    $q_j=v_j$, the triangle $T_j^-$ degenerates to the segment
    $[a,q_j]$, so that $\phi_{T_j^-} = h_{T_j^-}=0$ and
    $\sigma_j^-=0$, while the other triangle is positively oriented.}
  \label{fig:decomposition}
\end{figure}

In order to define our notion of a null-Lagrangian, we break up a
convex polygon in the plane containing a charge in its
  interior into finitely many right triangles as follows: Project the
charge onto the supporting line of an edge.  Then each of the vertices
of the edge gives a right triangle.  If the projection lies in the
  relative interior of the edge, we orient the triangles
positively. If the projection lies outside the edge, one triangle
  receives a negative sign. If it coincides with an endpoint, the
  collapsed triangle receives sign zero and the other receives a
  positive sign. This process is illustrated in Figure
  \ref{fig:decomposition}. A calibration then records the oriented
area of a triangle, the oriented opening angle at the charge, and its
mere existence. The area and the opening angle fully determine a
non-degenerate right triangle up to rotations and reflections.

This construction is a signed version of the orthoscheme
  decomposition used by Rogers \cite{rogers58}, who introduced it in
general dimension.  In the language of Coxeter \cite{coxeter}, we
construct an orthoscheme flag decomposition.  Our approach also has an
interpretation in terms of discrete exterior calculus \cite{hirani03},
which is a framework for structure-preserving discretizations of
  differential operators.

\subsubsection{The case of oriented, right triangles with charge at a
  vertex}\label{sec:triangle}

We start by parametrizing the triangles.  Given a charge $a \in \R^2$,
we say that $(T, \sigma)$ with $T\subset \R^2$ and
$\sigma \in \{\pm 1,0\}$ is an oriented right triangle with
charge at $a$ if there exists an orthogonal map $R_T \in O(2)$
and lengths $d_T>0$ and $h_T \geq 0$ such that
  \begin{align}
    T = \operatorname{conv}
    \left\{ a,\ a+d_TR_Te_1,\ a+d_TR_Te_1+h_TR_Te_2 \right\}.
  \end{align}
  If $\sigma = 0$, then $h_T = 0$ and the triangle degenerates to a
  line segment of length $d_T$. If $\sigma \neq 0$, then $h_T > 0$ and
  the set $T$ is the right triangle with apex at $a$, adjacent leg
  $d_T$ and opposite leg $h_T$. In both cases, the opening angle at
  $a$ is $\phi_T = \arctan (h_T / d_T) \in [0,\frac{\pi}{2})$, and
  $d_T$ is the distance from $a$ to the foot of the perpendicular. We
  prescribe the sign $\sigma$ independently of $\det R_T$ -- in the
  non-degenerate case, the latter distinguishes the two mirror
  placements of the triangle, not its orientation.

Let $\mathcal{T}_a$ be the set of all such triangles.  Given
$\xi = (\alpha, \beta, \gamma) \in \R^3$, the null-Lagrangian of
signed, charged right triangles is now the map
$w_\xi : \mathcal{T}_a \to \R$ defined by
\begin{align}\label{def:NL_triangle}
  w_\xi(T, \sigma) := \sigma  \left( \alpha |T| + \beta
  \phi_T \right) + \frac{\gamma}{2},
\end{align}
where $|T|$ is the area of the triangle $T$.

\subsubsection{A decomposition of charged, convex polygons into right
  triangles}

For the sake of completeness and to fix notation, we present the
details of the signed decomposition without relying on the
literature \cite{rogers58}.

We consider a closed convex polygon $P \subset \R^2$ with a
charge positioned at $a \in \operatorname{int}P$.  Let its
vertices be given as $v_j \in \R^2$ with $j=1,\ldots, J_P$, with
$J_P \geq 3$ and $v_{J_P+1} := v_1$. We order the vertices
  counterclockwise and parametrize the edges by the line
segments $l_j (s) := s v_{j+1} + (1-s) v_j$ for $s\in [0,1]$ and
$j=1,\ldots,J_P$.

Let $1 \leq j \leq J_P$ and $s_j \in \R$ be such that the nearest
point projection of $a$ onto the line $l_j(s)$ for $s \in \R$ is given
by $q_j = l_j(s_j)$.  We then get triangles
\begin{align}
  T_j^+ &  := \operatorname{conv}\{ a, q_j, v_{j+1}  \},\\
  T_j^- &  := \operatorname{conv}\{ a,v_j,  q_j \}.
\end{align}
As $T_j^\pm$ need not be a subset of $P$, we also sign the triangles with
\begin{align}
	\sigma_j^+  := \begin{cases}
		1 & \text{ if } s_j < 1,\\
		0 & \text{ if } s_j = 1,\\
		-1 & \text{ if } s_j >1,
	\end{cases} \qquad
	\sigma_j^-  := \begin{cases}
		1 & \text{ if } s_j >0 ,\\
		0 & \text{ if } s_j = 0,\\
		-1 & \text{ if } s_j < 0.
	\end{cases}
\end{align}
It is straightforward to check that
$(T_j^\pm , \sigma_j^\pm) \in \mathcal{T}_a$.  We denote the set
of decomposition triangles as
\begin{align}
  \mathcal{T}_P := \left\{ ( T_j^\pm, \sigma_j^\pm) : j=1,\ldots,
  J_P \right\}.
\end{align}
Here the index $j$ labels the edge $[v_j,v_{j+1}]$.

Extending $w_\xi$ for $\xi \in \R^3$ to charged, convex polygons, we
see that $w_\xi$ consists of an area term, an angle term, and an edge
counting term.

\begin{lemma}\label{lemma:calibration_cell}
  Let $\mathcal{P}_a$ be the set of convex polygons $P \subset \R^2$
  with a charge at $a \in \operatorname{int} P$.  Then, for all
  $\xi \in \R^3$ the map $w_\xi : \mathcal{P}_a \to \R$ defined by
	\begin{align}\label{def:NL_polygon}
          w_\xi (P) := \sum_{(T, \sigma) \in \mathcal{T}_P}
          w_\xi(T, \sigma)
	\end{align}
	satisfies
	\begin{align}
		w_\xi (P)  = \alpha |P| + 2\pi \beta + \gamma J_P.
	\end{align}
\end{lemma}

For the Voronoi cell $P_\triangle$ associated with the origin in the
triangular lattice $\triangle$, these definitions simplify
significantly. Indeed, we have $J_{P_\triangle}=6$, and the twelve
decomposition triangles are positively oriented and mutually
congruent. They are obtained by rotating $T_1^+$ and $T_1^-$ through
multiples of $\pi/3$. The corresponding sides and angles for each such
triangle $T_\triangle$ are
\begin{align}
  \phi_{\triangle} & = \frac{\pi}{6},\\
  d_{\triangle} & = \frac{1}{\sqrt[4]{12}}, \label{eq:dtriangle}\\
  h_\triangle& := \frac{d_\triangle}{\sqrt{3}},\\
  |T_\triangle| & = \frac{1}{12},\\
  w_\xi(T_\triangle, 1) & = \frac{\alpha}{12} +\frac{\pi \beta
                               }{6} + \frac{\gamma}{2}. 
\end{align}

\subsubsection{Null-Lagrangians of periodic Voronoi diagrams}

\begin{definition}
  For $\{a_i\} \in \mathcal{A}_N^\lambda$, we define the Voronoi cell
  $P_i \subset \R^2$ of the charge $a_i$ by considering the periodic
  lifting
  $\cup_{i=1}^N \left( a_i + \sqrt{N \lambda} \, \Z e_1 + \sqrt{N /
      \lambda} \, \Z e_2 \right)$ and using the Euclidean distance in
  $\R^2$.  For $\xi \in \R^3$, the Voronoi null-Lagrangian
  $w_\xi : \mathcal{A}_N^\lambda \to \R$ is simply the map
\begin{align}
  w_\xi(\{a_i\}) := \frac{1}{N} \sum_{i=1}^N  w_\xi(P_i).
\end{align}
\end{definition}
The analogue of Lemma \ref{lemma:calibration_cell} now exploits the
global topology of $\T_N^\lambda$.

\begin{lemma}\label{lemma:calibration_diagram}
  Let $\{a_i\} \in \mathcal{A}_N^\lambda$, let $\xi \in \R^3$, and
  consider the corresponding null-Lagrangian $w_\xi$. Then
  \begin{align}
    \label{eq:weuler}
    w_\xi(\{a_i\}) = \alpha + 2\pi\beta + 6\gamma
    - \frac{2\gamma}{N} \sum_{v \in \mathcal{V}} (\deg(v) - 3),
  \end{align}
  where $\mathcal V$ is the set of Voronoi vertices in
    $\T_N^\lambda$ and $\deg(v)$ is the number of Voronoi edges
    meeting at a lift of $v$ in the periodic Voronoi tessellation of
    $\R^2$.
\end{lemma}

As a result of the additional vertex sum on the right-hand side of
\eqref{eq:weuler}, calling $w_\xi$ a null-Lagrangian of Voronoi
diagrams is a bit of a misnomer.  However, since $\deg(v)\ge3$, for
$\gamma<0$ and $\alpha+2\pi\beta+6\gamma=w_\xi(P_\triangle)$, we have
$w_\xi(\{a_i\})\ge w_\xi(P_\triangle)$, and $w_\xi$ can be understood
as a calibration of the triangular lattice in this problem.

All the remaining work lies in reducing the problem of
crystallization of the two-dimensional Coulomb system to calibrating
the triangular lattice.

\subsection{Building the calibration}

The null-Lagrangians above were assembled bottom-up, from triangles to
cells to the whole tessellation.  The calibration is obtained by
going the opposite way. We start from a Fenchel--Legendre dual
representation of the Coulomb interaction and use an explicit
comparison potential to split a lower bound on the energy into
contributions of the triangles in the decomposition of the Voronoi
cells.  Each contribution is an integral that depends only on the two
leg lengths of the right triangle. We then choose the null-Lagrangian
that matches this lower bound to first order at the triangular
lattice, and show that the resulting bound is coercive to second
order; this last step is where the computer assistance enters.

\subsubsection{Localizing the Coulomb interaction}\label{sec:localize}

Our starting point is Fenchel--Legendre duality, which here expresses
the Coulomb energy $w$ as a concave functional of test potentials
\cite{lms:jns20,dmrs:sima20}.

\begin{lemma}\label{lem:dual}
  Let $\{a_i\} \in \mathcal{A}_N^\lambda$, and let $U$ be as in
  Definition \ref{def:U}.  Let
  $V \in C^{0,1}_{\mathrm{loc}}( \T_N^\lambda \setminus \{a_i\})$ be
  such that $\nabla (V-U) \in L^2(\T_N^\lambda)$, and suppose that for
  all $i =1,\ldots, N$ the map $V_i(x) := V(x) + \log|x-a_i|$ has a
  Lipschitz-continuous extension to $x=a_i$ in a neighborhood of
  $a_i$.  Consider
\begin{align}
  I(V):= - \lim_{\eps \to 0}\left(\frac{1}{4\pi} \int_{\T_N^\lambda
  \setminus \cup_{i=1}^N B_\eps(a_i)} |\nabla  V |^2 \intd x +
  \frac{N}{2} \log \eps  \right)
  + \sum_{i=1}^N V_i(a_i) - \int_{\T_N^\lambda}  V \intd x ,
\end{align}
where the limit exists.
Then we have
\begin{align}
  w(\{a_i\}) = \frac{I(U)}{N} =  \frac{I(V)}{N} +\frac{1}{4\pi
  N}\int_{\T_N^\lambda}|\nabla U-\nabla V|^2\intd x \geq
  \frac{I(V)}{N} .
\end{align}
\end{lemma}

Lower bounds on $w$ can therefore be produced by choosing a good
comparison potential $V$, which may be constructed cell by cell, or
even triangle by triangle.

\begin{definition}
  Let $(T, \sigma)\in \mathcal{T}_0$ be an oriented triangle as in
  Section \ref{sec:triangle} with charge at the origin, lengths
  $d_T>0$, $h_T\geq 0$, and opening angle
  $\phi_T = \arctan(h_T / d_T) \in [0,\frac{\pi}{2}) $.  We use polar
  coordinates $r>0$ and $\phi \in [0,\phi_T]$, and assume
  $R_T=\operatorname{id}_{\R^2}$ for definiteness.  Let
  $s(\phi) := d_T \tan \phi \in [0, h_T]$ and let
  $t(\phi) := d_T \sec \phi \in \left[ d_T, \sqrt{d_T^2 + h_T^2} \,
  \right]$ be the distance from the charge to the edge in direction
  $\phi$, see Figure \ref{fig:match_lengths}.  Then we take the
  comparison potential $V_T : T \to \R$ defined as
\begin{align}
  V_T(r \cos \phi, r \sin \phi) := V(t(\phi); r)
\end{align}
for $r \in (0,t(\phi)]$, where we define $V(t;\cdot)$ for $t>0$ as
follows:

We distinguish three cases in terms of the in- and outradii
$r_\triangle^{\mathrm{in}} := d_\triangle$ and
$r_\triangle^{\mathrm{out}} := \frac{2d_\triangle}{\sqrt{3}}$ of
$P_\triangle$.

\begin{figure}[t]
  \centering
\begin{tikzpicture}[x=.85cm,y=.85cm,>=Stealth,font=\small,
 outline/.style={line width=.8pt,black!75},
 ray/.style={line width=1.2pt,red!75!black}]
\def\matchgeneralx{2.5}
\def\matchgeneraly{2.15}
\def\matchrefx{2.686}
\def\matchradius{2.9}
\pgfmathsetmacro{\matchgeneralrayy}{sqrt(\matchradius*\matchradius-\matchgeneralx*\matchgeneralx)}
\pgfmathsetmacro{\matchrefheight}{\matchrefx/sqrt(3)}
\pgfmathsetmacro{\matchrefradius}{2*\matchrefheight}
\pgfmathsetmacro{\matchrefrayy}{sqrt(\matchradius*\matchradius-\matchrefx*\matchrefx)}
\pgfmathsetmacro{\matchgeneralangle}{acos(\matchgeneralx/\matchradius)}
\pgfmathsetmacro{\matchrefangle}{acos(\matchrefx/\matchradius)}
\begin{scope}
 \fill[black!3] (2.5,-1.3)--(2.5,2.15)--(.7,3.0)--(-2,2.4)
  --(-2.8,.2)--(-1.6,-2)--(.9,-2.3)--cycle;
 \fill[blue!10] (0,0)--(\matchgeneralx,0)--(\matchgeneralx,\matchgeneraly)--cycle;
 \draw[outline] (2.5,-1.3)--(2.5,2.15)--(.7,3.0)--(-2,2.4)
  --(-2.8,.2)--(-1.6,-2)--(.9,-2.3)--cycle;
 \draw[outline] (0,0)--(\matchgeneralx,\matchgeneraly);
 \draw[dashed,black!60] (0,0)--(\matchgeneralx,0);
 \draw[blue!65!black,line width=1.2pt] (\matchgeneralx,0)--(\matchgeneralx,\matchgeneraly);
 \draw[ray] (0,0)--(\matchgeneralx,\matchgeneralrayy) node[pos=.68,below,sloped] {$t$};
 \draw[black!65] (\matchgeneralx-.17,0)--(\matchgeneralx-.17,.17)--(\matchgeneralx,.17);
 \draw (.6,0) arc[start angle=0,end angle=\matchgeneralangle,radius=.6];
 \fill (0,0) circle (2pt);
 \fill[red!75!black] (\matchgeneralx,\matchgeneralrayy) circle (1.8pt);
 \draw[black!45,line width=.4pt] (0,-.12)--(0,-.55);
 \draw[black!45,line width=.4pt] (\matchgeneralx,-.12)--(\matchgeneralx,-.55);
 \draw[<->,black!70,line width=.5pt] (0,-.43)--(\matchgeneralx,-.43)
   node[midway,below=3pt] {$d_T$};
 \draw[blue!55!black,line width=.4pt] (\matchgeneralx+.07,0)--(\matchgeneralx+.64,0);
 \draw[blue!55!black,line width=.4pt] (\matchgeneralx+.07,\matchgeneralrayy)--(\matchgeneralx+.64,\matchgeneralrayy);
 \draw[<->,blue!65!black,line width=.5pt]
   (\matchgeneralx+.49,0)--(\matchgeneralx+.49,\matchgeneralrayy)
   node[midway,right=3pt] {$s$};
 \node at (.95,.23) {$\phi$};
 \node at (0,3.65) {(a) Convex polygon};
\end{scope}
\begin{scope}[shift={(8,0)}]
 \fill[black!3] (\matchrefx,\matchrefheight)--(0,\matchrefradius)
  --(-\matchrefx,\matchrefheight)--(-\matchrefx,-\matchrefheight)
  --(0,-\matchrefradius)--(\matchrefx,-\matchrefheight)--cycle;
 \fill[blue!10] (0,0)--(\matchrefx,0)--(\matchrefx,\matchrefheight)--cycle;
 \draw[outline] (\matchrefx,\matchrefheight)--(0,\matchrefradius)
  --(-\matchrefx,\matchrefheight)--(-\matchrefx,-\matchrefheight)
  --(0,-\matchrefradius)--(\matchrefx,-\matchrefheight)--cycle;
 \draw[outline] (0,0)--(\matchrefx,\matchrefheight) node[pos=.62,above=3pt,sloped] {$r_\triangle^{\mathrm{out}}$};
 \draw[dashed,black!60] (0,0)--(\matchrefx,0);
 \draw[blue!65!black,line width=1.2pt] (\matchrefx,0)--(\matchrefx,\matchrefheight);
 \draw[ray] (0,0)--(\matchrefx,\matchrefrayy) node[pos=.82,below,sloped] {$t$};
 \draw[black!65] (\matchrefx-.17,0)--(\matchrefx-.17,.17)--(\matchrefx,.17);
 \draw (.6,0) arc[start angle=0,end angle=\matchrefangle,radius=.6];
 \draw (.69,0) arc[start angle=0,end angle=\matchrefangle,radius=.69];
 \fill (0,0) circle (2pt);
 \fill[red!75!black] (\matchrefx,\matchrefrayy) circle (1.8pt);
 \draw[black!45,line width=.4pt] (0,-.12)--(0,-.55);
 \draw[black!45,line width=.4pt] (\matchrefx,-.12)--(\matchrefx,-.55);
 \draw[<->,black!70,line width=.5pt] (0,-.43)--(\matchrefx,-.43)
   node[midway,below=3pt] {$r_\triangle^{\mathrm{in}}$};
 \node at (1.45,.20) {$\theta$};
 
 \node at (0,3.65) {(b) Regular hexagon};
\end{scope}
\end{tikzpicture}
  \caption{(a) A Voronoi cell $P$ and the right triangle $T$ whose
      edge lies at distance $d_T$ from the charge. Along the ray of
      polar angle $\phi$, the charge is at distance $t$ from the edge,
      which the ray meets at height $s$. (b) The Voronoi cell
      $P_\triangle$ with its right triangle; for
      $t \in [r_\triangle^{\mathrm{in}},
      r_\triangle^{\mathrm{out}}]$, the polar angle
      $\theta\in [0,\frac{\pi}{6}]$ is the unique one for which the
      charge is at distance $t$ from the edge.
      \label{fig:match_lengths} }
\end{figure}
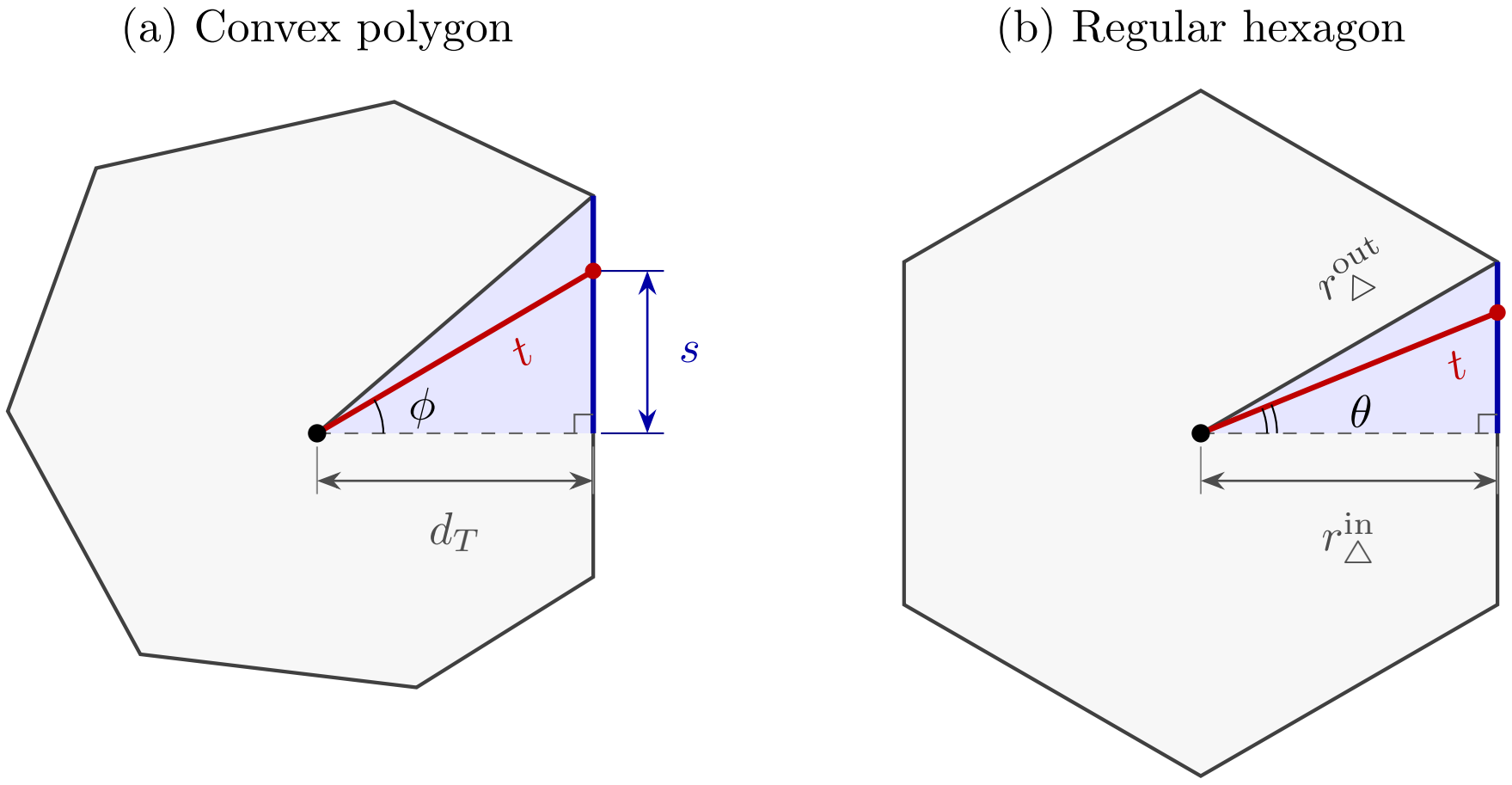

\begin{itemize}
\item If
  $t \in[r_\triangle^{\mathrm{in}},r_\triangle^{\mathrm{out}}]$, we
  can match $t$ to the length of a line in direction
  $\theta(t) \in [0,\frac{\pi}{6}]$ from the center to the boundary
  of the Voronoi cell $P_\triangle$ belonging to the triangular
  lattice $\triangle$.  In other words, we define $V_T$ along the line
  in direction $\phi$ via
  \begin{align}
    V(t; r) := U_\triangle (r, \theta(t))
  \end{align}
  for $\theta(t) := \arccos(r_\triangle^{\mathrm{in}}/t)$ and
  $r \in (0,t]$, where we use polar coordinates for $U_\triangle$ with
  the angle measured from the direction of a nearest neighbor.  This
  choice is forced if we want $V_T= U_\triangle$ for
  $T = T_\triangle$.

\item If $t >r_\triangle^{\mathrm{out}}$, we take the triangular
  potential in the direction of a vertex
  \begin{align}
    V(t ;r) := U_\triangle
    \left(\min\left\{r,r_\triangle^{\mathrm{out}}\right\},
    \frac{\pi}{6}\right)
  \end{align}
  for $r \in (0,t]$.  Essentially, this means extending
  $\theta(t) := \frac{\pi}{6}$ as a constant above the range
  $[r_\triangle^{\mathrm{in}},r_\triangle^{\mathrm{out}}]$.  This
  constant radial extension matches the vertex-ray potential and its
  radial derivative at $r=r_\triangle^{\mathrm{out}}$, since a vertex
  of $P_\triangle$ is a critical point of $U_\triangle$ by threefold
  symmetry.

\item If $t<r_\triangle^{\mathrm{in}}$, we define
  \begin{align}
    V(t;r)
    := U_\triangle(r,0)
    - \left(1-\frac{t}{r_\triangle^{\mathrm{in}}}\right)
      \left(\frac{t}{r_\triangle^{\mathrm{in}}}\right)^{12}
      \left.\partial_\phi^2
      U_\triangle(r,\phi)\right|_{\phi=0}
  \end{align}
  for $r\in(0,t]$.  This is a damped first-order continuation of the
  exact profile across $t=r_\triangle^{\mathrm{in}}$: it matches both
  the value and the first derivative with respect to $t$ at the join.
  The factor $(t/r_\triangle^{\mathrm{in}})^{12}$ suppresses the
  correction for short radial lengths.
\end{itemize}
\end{definition}

Apart from the replacement of the three-dimensional potential by the
two-dimensional one and the absence of the vertical variable, this is
the comparison potential of \cite{ms:wigner}. Its basic properties are
collected below.

\begin{lemma}\label{lem:field}
  We have
  $V_{T_\triangle} =U_\triangle|_{T_\triangle}$.
  Furthermore, for all $r >0$, the map
  $t \mapsto V(t;r)$ for $t \geq r$ is $C^1$, including at the
  joins.  If $T \in \mathcal{T}_0$ is a right triangle with apex at
  $0$, then the following holds:
 \begin{enumerate}[(i)]
 \item The map $x\mapsto V_T(x)+\log |x|$ has a
   Lipschitz-continuous extension to the origin with value
    \begin{equation}\label{eq:point-value}
      U_\triangle^{\mathrm{reg}}(0)=2w_\triangle.
    \end{equation}
    \item The boundary values of
    $V_T$ for $x \in T$ on the base only depend on $|x|$.
  \end{enumerate}
\end{lemma}

Importantly, the comparison potentials of neighboring cells match
along their common edge.  Indeed, if $P_i$ and $P_j$ are adjacent cells
of the lifted Voronoi tessellation, with charges $a_i$ and $a_j$ and
comparison potentials $V_i$ and $V_j$, then each point $x$ of the
shared edge has $t:=|x-a_i|=|x-a_j|$, so that
\begin{align*}
  V_i(x)=V(t;t)=V_j(x).
\end{align*}
Inside a cell, neighboring sectors also produce the same values on the
rays through the vertices, since there they have the same radial
endpoint. Hence the local pieces fit together into a periodic
potential that is continuous away from the charges and, by
Lemma~\ref{lem:field}, is admissible in Lemma~\ref{lem:dual}.

\subsubsection{The lower bound at the triangle level}

Lemma \ref{lem:field} allows us to associate with a positively
oriented triangle $T \in \mathcal{T}_0$ the lower bound functional
\begin{align}\label{def:comparison_energy_single_cell}
  \begin{split}
    I\left(T\right) & := - \lim_{\eps \to 0}\left(\frac{1}{4\pi}
      \int_{T \setminus B_\eps(0)} |\nabla V_T |^2 \intd x +
      \frac{\phi_T}{4 \pi} \log \eps \right) + \frac{\phi_T}{\pi}
    w_\triangle - \int_{T} V_T \, \intd x .
  \end{split}
\end{align}
For an arbitrary oriented triangle $(T, \sigma) \in \mathcal{T}_0$,
  we put
  \begin{align}
    I(T, \sigma) := \sigma I(T'),
  \end{align}
 with $T'$ the positively oriented copy of $T$. For degenerate
  triangles this gives $I(T, \sigma) := 0$, in agreement with the
  limit $h_T\to 0$.

  We focus on positively oriented triangles first.  Note that
\begin{align}
	w_\triangle = 12 I(T_\triangle),
\end{align}
so the lower bound is exact for the triangular lattice.  The structure
of the comparison potential reduces the integration to two functions of
one variable, defined along the rays of the triangles. For $t>0$, let
\begin{align}
  f(t)&:=-\int_0^t V(t;r)\,r\,\intd r
  -\frac{1}{4\pi}\lim_{\eps\to0}
  \left(
    \int_\eps^t |\partial_r V(t;r)|^2 \, r\,\intd r + \log \eps
  \right),\\
  e(t)&:=\frac{t^2}{4\pi}\int_0^t
    |\partial_t V(t;r)|^2\, \frac{\intd r}{r}
    \geq0.
\end{align}
Per unit polar angle, $f(t)$ contains the radial part of the gradient
energy and the background term, with the Coulomb singularity removed,
whereas $e(t)$ captures the angular part of the gradient energy: since
\begin{align}
  \partial_\phi V_T(r\cos \phi, r \sin\phi)
  =t(\phi)\tan\phi\,\partial_t V(t(\phi);r),
\end{align}
the angular gradient contributes $-e(t(\phi))\tan^2\phi$ per unit polar
angle to $I(T)$. 

\begin{lemma}\label{lemma:sector_reduction}
  The functions $e,f:(0,\infty)\to\R$ defined above are continuous
  and piecewise smooth. For every positively oriented triangle
  $T$, we have
  \begin{align}\label{eq:sector_reduction}
    I(T)
    =\int_0^{\phi_T}
      \left(f(t(\phi))-e(t(\phi))\tan^2\phi\right)\intd\phi
      +\frac{\phi_T}{\pi}w_\triangle.
  \end{align}
  The identity also holds for degenerate triangles, with both
  sides equal to zero.
\end{lemma}

To get rid of the trigonometric dependence through $t(\phi)$ in
\eqref{eq:sector_reduction}, one may instead write $T = T(d,h)$ in
terms of its legs $d$ and $h$ and integrate in $s = d \tan \phi$.
Then $t = \sqrt{d^2 + s^2}$ and
\begin{align}
  \label{eq:IThd}
  I(T(d,h))= \int_0^{h} \frac{ d^2 f\left(\sqrt{d^2 + s^2}\right) -
  s^2e\left(\sqrt{d^2 + s^2}\right)}{d(d^2 +s^2)} \intd s +
  \frac{w_\triangle }{\pi} \arctan \frac{h}{d}.
\end{align}

On the frozen branch $t \geq r_\triangle^{\mathrm{out}}$, we have
$e(t) = 0$, and $f(t)$ is an affine function of $t^2$. For the
logarithmic kernel, its slope can be computed exactly: adding to the
triangular lattice its translates by $\pm$ a vertex of $P_\triangle$
produces a triangular lattice of three times the density, whence
$U_\triangle(r_\triangle^{\mathrm{out}}, \frac{\pi}{6}) = -\frac14
\log 3$ and
\begin{align}
  \label{eq:fout}
  f(t) = f(r_\triangle^{\mathrm{out}}) + \frac{\log 3}{8} \left( t^2 -
  (r_\triangle^{\mathrm{out}})^2 \right), \qquad t \geq
  r_\triangle^{\mathrm{out}}.
\end{align}

\subsubsection{Evaluation of $f(t)$ and $e(t)$}
\label{sec:evaluation-et-ft}

To compute $f(t)$ and $e(t)$, we use the Ewald representation of
$U_\triangle$, which writes the potential as a sum of rapidly
converging series over the triangular lattice and over its reciprocal
lattice
\begin{align}
  \triangle^*
  &=v_1^*\Z+v_2^*\Z,
  &v_1^*&=(\sqrt{3}\,d_\triangle,-d_\triangle),
  &v_2^*&=(0,2d_\triangle),
\end{align}
whose generators are dual to those of $\triangle$, i.e.,
$v_i^*\cdot v_j=\delta_{ij}$. With Ewald parameter $\sqrt{\pi}$, we
have
\begin{align}
  U_\triangle(x)
  &=\frac12 \sum_{p \in \triangle} E_1 \left( \pi |x - p|^2 \right)
    +\sum_{k\in\triangle^*\setminus\{0\}}
    \frac{e^{-\pi |k|^2}}{2 \pi |k|^2} \cos(2\pi k\cdot x) -
    \frac12, \\
  E_1(u)
  &:= \int_u^\infty \frac{e^{-s}}{s} \, \intd s, \qquad u > 0.
\end{align}
This follows by screening each charge with a Gaussian of opposite
sign: the screened charges give the short-range terms
$\frac12 E_1(\pi|x-p|^2)$, and Poisson summation for the smooth
remainder gives the Fourier series; the constant $-\frac12$ ensures
zero mean. For the regular part of the potential, the self term takes
the form
\begin{align}
  \frac12 E_1(\pi |x|^2) + \log |x| = \frac12 \left(
  \operatorname{Ein}(\pi |x|^2) - \gE - \log \pi \right), \qquad
  \operatorname{Ein}(u) := \int_0^u \frac{1 - e^{-s}}{s} \, \intd s,
\end{align}
with $\gE$ the Euler--Mascheroni constant; the right-hand side is an
entire function of $|x|^2$. In particular,
\begin{align}
  w_\triangle = - \frac{\gE + \log \pi + 1}{4} + \frac14 \sum_{p \in
  \triangle \setminus \{0\}} E_1(\pi |p|^2) + \sum_{k \in \triangle^*
  \setminus \{0\}} \frac{e^{-\pi |k|^2}}{4 \pi |k|^2}.
\end{align}
On bounded regions of space, the terms of both lattice sums decay like
Gaussians in the lattice indices. Derivatives of $V$ and of its energy
density are computed by term-by-term differentiation, implemented as
automatic differentiation with interval coefficients. For
$t \in [r_\triangle^{\mathrm{in}}, r_\triangle^{\mathrm{out}}]$, we
parametrize the ray of length $t$ linearly in
$\tau = \sqrt{t^2 - d_\triangle^2}$, which makes the integrands of
$f(t)$ and $e(t)$ smooth even functions of $\tau$. For
$t < r_\triangle^{\mathrm{in}}$, the integrals reduce to primitives of
products of $U_\triangle(r, 0)$, $\partial_\phi^2 U_\triangle(r,0)$
and their radial derivatives.

\begin{figure}[t]
  \centering
  \includegraphics[width=\textwidth]{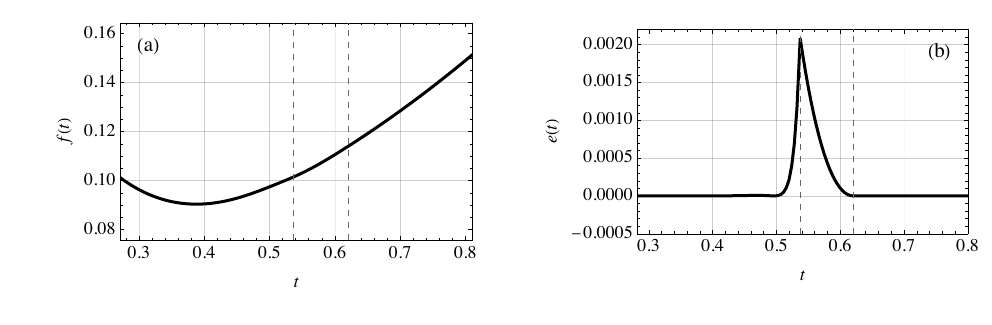}
  \caption{The plots of functions $f(t)$ and $e(t)$ evaluated
    numerically. The dashed lines mark 
    $t = r_\triangle^{\mathrm{in}}$ and $t = r_\triangle^{\mathrm{out}}$,
    where the branches of $V(t;\cdot)$ meet. For
    $t \ge r_\triangle^{\mathrm{out}}$, $e(t) = 0$ and $f(t)$ is given
    by \eqref{eq:fout}. Both functions are continuously differentiable,
    except at $t = r_\triangle^{\mathrm{in}}$, where $e'(t)$ jumps.
    \label{fig:slice}}
\end{figure}

In two dimensions, every integral entering $f(t)$ and $e(t)$ is
one-dimensional, and we evaluate them by quadrature with rigorous
Taylor remainder bounds. The plots of $f(t)$ and $e(t)$ are shown in
Figure \ref{fig:slice}. Combined with bounds on the truncated lattice
sums and on the quadrature errors, interval arithmetic provides
enclosures of $e(t)$, $f(t)$ and the needed derivatives on intervals
of $t$, following the approach of \cite{mn:cmp26+}. At the joins, the
enclosures include both one-sided formulas. Owing to \eqref{eq:fout},
only a bounded range of $t$ has to be treated numerically.

\subsubsection{The calibration coefficients and the calibration bound}

Next, the coefficients $\xi \in \R^3$ of Section
\ref{sec:decomposition_cell} are fitted to first order to
$I(T(d_\triangle, h_\triangle))$.  For the comparison potential $V_T$
chosen above, this fit alone pins down the calibration. The area
coefficient is dictated by scaling: dilating the triangular lattice by
a factor $\sigma > 0$ shifts its renormalized energy per unit cell by
the constant $\frac12 \log \sigma$, so that $\alpha^* = \frac14$.

\begin{lemma}
  There exists a unique vector
  $\xi^* = (\alpha^*,\beta^*,\gamma^*) \in \R^3$ such that
  \begin{align}
    I(T(d_\triangle,h_\triangle)) & =
                                    w_{\xi^*}(T(d_\triangle,h_\triangle)),\\
    \partial_d I(T(d_\triangle,h_\triangle)) &= \partial_d
                                               w_{\xi^*}(T(d_\triangle,h_\triangle)),\\
    \partial_h I(T(d_\triangle,h_\triangle)) &= \partial_h
                                               w_{\xi^*}(T(d_\triangle,h_\triangle)),
  \end{align}
  and we have
  \begin{align}
    \alpha^* = \frac14, \qquad \beta^* = f(r_\triangle^{\mathrm{out}})
    + \frac{w_\triangle}{\pi} - \frac{(r_\triangle^{\mathrm{out}})^2}{8},
    \qquad \gamma^* = \frac{w_\triangle - \alpha^* - 2 \pi \beta^*}{6}.
  \end{align}
  Furthermore, $\beta^* < 0$ and $\gamma^* < 0$.
\end{lemma}

\noindent Consequently,
  \begin{align}
    \label{eq:cal*}
    \alpha^* + 2 \pi \beta^* + 6 \gamma^* = w_\triangle.
  \end{align}
  The numerical values are $\beta^* \approx -0.1443908$ and
  $\gamma^* \approx -0.00055411$; note that $\gamma^*$ is again
  comparatively small.

  It thus remains to show that $I(T(d,h)) \geq w_{\xi^*}(T(d,h))$ for
  all leg lengths $d>0$ and $h\geq 0$ that may occur in a minimizing
  configuration $a \in \mathcal{A}_N^\lambda$.  A separation argument
  of Lieb \cite{lewin19}, which compares the potential of a charge
  with that of the closest charge plus the potential of the
  neutralizing uniform background in a disk around it, plus the
  harmonic potential of the rest of the charges \cite{lieb:pers},
  shows that the charges are separated by an explicit universal
  distance, for every $N \geq 2$.

Distances are again measured in
  $\R^2 / (\sqrt{N \lambda} \, \Z \times \sqrt{N/\lambda} \, \Z)$.

\begin{proposition}\label{prop:separation}
  Let $d_0 := 1/(2\sqrt{\pi})$. For all $N \geq 2$, any two charges
  $a_i$ and $a_j$ with $i\neq j$ of a minimizer
  $\{a_i\} \in \mathcal{A}_N^\lambda$ of $w$ satisfy
	\begin{align}
		|a_i-a_j| \geq 2d_0.
	\end{align}
\end{proposition}

When, in addition, $\sqrt{N\lambda}\geq 2d_0$, each charge is also at
distance at least $2d_0$ from its own periodic copies, and therefore
$d_T\geq d_0$ for every decomposition triangle of a minimizer.  Three
situations must be handled: both triangles generated by a Voronoi edge
are positively oriented; one of them is negatively oriented; or a
triangle is degenerate. The corresponding estimates are collected in
the next proposition.

\begin{proposition}\label{prop:computer}
  Let $d\geq d_0$.
  \begin{enumerate}[(i)]
  \item For all $h > 0$, we have
    \begin{equation}\label{eq:computer-i}
      I(T(d,h))\geq w_{\xi^*}(T(d,h)),
    \end{equation}
    with equality if and only if $d=d_\triangle$ and $h=h_\triangle$.
  \item For all $0 < h_0<h_1$, we have
    \begin{equation}\label{eq:computer-ii}
      I(T(d,h_1))-I(T(d,h_0))
      > w_{\xi^*}(T(d,h_1))-w_{\xi^*}(T(d,h_0))+\gamma^*,
    \end{equation}
    where $T(d,h)$ denotes the positively oriented triangle.
    \item For $h=0$, we have
        \begin{align}
          I(T(d,0)) > w_{\xi^*}(T(d,0)).
        \end{align}
  \end{enumerate}
\end{proposition}

  \begin{remark}
    The proof of Proposition \ref{prop:computer} actually gives more:
    uniformly in $h \geq 0$, the calibration deficit
    $I(T(d,h))-w_{\xi^*}(T(d,h))$ dominates a positive multiple of
    $(d-d_\triangle)^2$ for $d$ close to $d_\triangle$ and is bounded
    away from zero for $d$ outside any fixed neighborhood of
    $d_\triangle$; moreover, \eqref{eq:computer-ii} holds with a
    uniform margin. The constants in Theorem \ref{thm:rigidity} come
    from these bounds.
  \end{remark}

\begin{figure}[t]
  \centering
  \includegraphics[width=10cm]{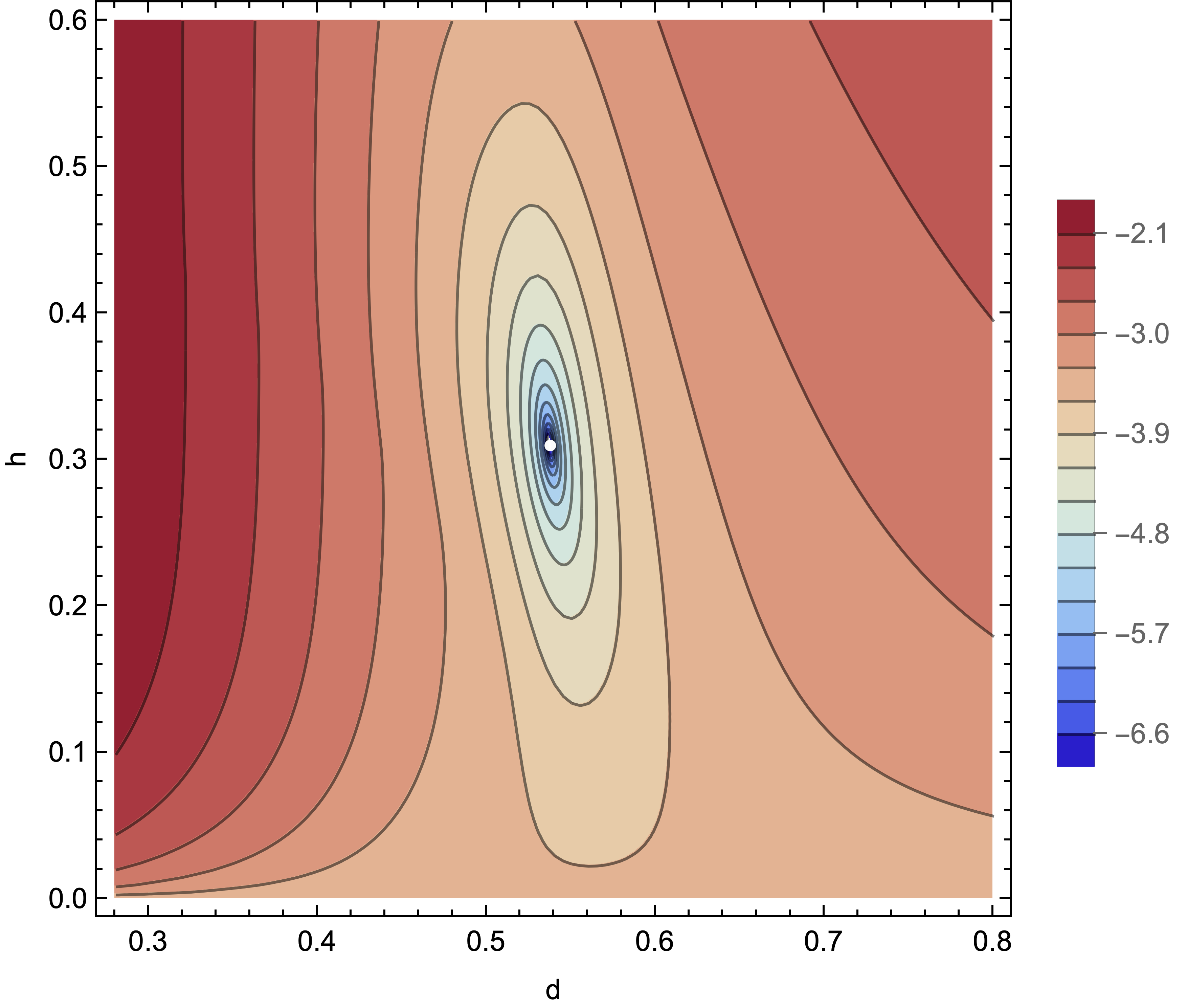}
  \caption{The calibration deficit
    $\log_{10}( I(T(d,h)) - w_{\xi^*}(T(d,h)))$ as a function of $d$
    and $h$. The point $(d_\triangle, h_\triangle)$ is marked by a
    white dot.}
  \label{fig:psi}
\end{figure}

  Figure \ref{fig:psi}, which plots the difference
  $I(T(d,h))-w_{\xi^*}(T(d,h))$ over the relevant range of $(d, h)$,
  visualizes Proposition \ref{prop:computer}(i). Part (ii) of the
  proposition concerns a Voronoi edge onto whose supporting line the
  charge projects outside the edge itself. The edge then generates a
  larger, positively oriented triangle $T_1=T(d,h_1)$ and a smaller,
  negatively oriented one $T_0=T(d,h_0)$, where $0<h_0<h_1$. The
  constant term $\frac12 \gamma^* < 0$ of the null-Lagrangian does not
  depend on the orientation, hence
  \begin{align}
    w_{\xi^*}(T_1,1)+w_{\xi^*}(T_0,-1)
    =w_{\xi^*}(T_1,1)-w_{\xi^*}(T_0,1)+\gamma^*.
  \end{align}
  Part~(ii) therefore says that $I(T_1)-I(T_0)$ is strictly larger
  than the null-Lagrangian of the signed pair, which cannot be deduced
  by taking the difference of two instances of part~(i).

  The proof of Proposition \ref{prop:computer} reduces to four
  inequalities for $f$ and $e$ on explicit ranges of $d$, $h$ and $t$,
  each certified by interval arithmetic. The first is a strict lower
  bound on the partial integrals in \eqref{eq:IThd}, for $d$ outside a
  window around $d_\triangle$ and for short triangles. Inside the
  window, the second fixes the sign of the integrand in
  \eqref{eq:IThd}, and the third makes the minimum over $h$ of the
  calibration deficit a unimodal function of $d$. The fourth bounds
  the negative variation of the integral in $h$ and yields
  \eqref{eq:computer-ii} with a uniform margin. Long triangles, with
  $d^2 + h^2 \ge (r_\triangle^{\mathrm{out}})^2$, are handled
  explicitly using \eqref{eq:fout}. At $(d_\triangle, h_\triangle)$,
  both the deficit and its gradient vanish, so this point is never
  evaluated numerically; it is handled by the exact first-order
  identities defining $\xi^*$, together with the sign conditions. The
  precise inequalities, parameter ranges and certificates, as well as
  the verification code, will appear in the forthcoming paper.

Now let $\{a_i\} \in \mathcal A^\lambda_N$, $N \geq 2$, be a minimizer
on a torus with $\sqrt{N\lambda}\geq 2d_0$. Putting the above
estimates together, we obtain
  \begin{multline}
    \label{eq:assembly}
    Nw(\{a_i\}) \ge I(V) =\sum_i\sum_{(T,\sigma)\in\mathcal T_{P_i}}
    I(T, \sigma) \ \ge\ \sum_i
    w_{\xi^*}(P_i)  \\
    =N\Big(\alpha^*+2\pi\beta^*+
    6\gamma^*-\frac{2\gamma^*}N\sum_v(\deg v-3)\Big)\ \ge\
    Nw_\triangle. \qquad
  \end{multline}
  In the case of equality, there can be no negatively oriented or
  degenerate triangles, and all others must be congruent to
  $T_\triangle$. Every Voronoi cell is then a regular hexagon of unit
  area, so the lifted configuration is a triangular lattice of
  covolume one. It remains to lift the restrictions on $N$ and on the
  size of the torus. For an arbitrary competitor
  $\{a_i\} \in \mathcal A^\lambda_N$, consider its periodic extension
  to a large supercell $\T^\lambda_{k^2 N}$, $k \in \N$. The extension
  has the same energy density, which is at least the minimum of $w$
  over $\mathcal A^\lambda_{k^2 N}$. Applying the argument above to
  the minimizers on the supercell yields \eqref{eq:universal_bound}.
  If the competitor achieves $w_\triangle$, its extension minimizes
  $w$ on the supercell, and the characterization of the equality case
  carries over. This completes the proof of Theorem \ref{thm:bound}.

  Inequality \eqref{eq:assembly} actually follows from the identity
  \begin{align}
    \label{eq:exact}
    E(\{a_i\}) = \frac{1}{4\pi} \int_{\T_N^\lambda} |\nabla U -
    \nabla V|^2 \intd x + \sum_i\sum_{(T,\sigma)\in\mathcal T_{P_i}}
    \big( I(T, \sigma) - w_{\xi^*}(T, \sigma) \big) - 2 \gamma^*
    \sum_v (\deg v - 3),
  \end{align}
  which holds for all configurations in which charges and their
  periodic copies are at distance at least $2 d_0$ from one another.
  Once the terms of the middle sum are grouped edge by edge, every term
  on the right-hand side is nonnegative, and the quantitative bounds
  stated in the remark after Proposition \ref{prop:computer} measure
  how far the edges are from those of the regular hexagon. The proof
  of Theorem \ref{thm:rigidity} builds on this identity.

  The proofs of the other results, which combine the quantitative
  coercivity of the calibration with stability estimates for lattices
  and arithmetic constructions, will appear in the forthcoming paper.

\bibliographystyle{plain}

\bibliography{../../nonlin,../../stat,../../mura}

\end{document}